\documentclass[11pt,a4paper]{article}
\usepackage[margin=28mm,top=25mm,bottom=26mm]{geometry}
\usepackage{amsmath,amssymb,amsthm,microtype}
\usepackage[hidelinks]{hyperref}
\hypersetup{pdftitle={The permanent in the squarefree Nullsack and Knapsack polynomials},pdfauthor={Mihai Prunescu}}
\newtheorem{theorem}{Theorem}[section]
\newtheorem{proposition}[theorem]{Proposition}
\newtheorem{lemma}[theorem]{Lemma}
\newtheorem{corollary}[theorem]{Corollary}
\newcommand{\C}{\mathbb C}
\newcommand{\Q}{\mathbb Q}
\newcommand{\Per}{\operatorname{Per}}
\newcommand{\bL}{\underline L}
\newcommand{\cO}{\mathcal O}
\newcommand{\dd}{\partial_u}
\newcommand{\rate}{\mathcal H}
\newcommand{\doi}[2]{\href{https://doi.org/#1}{#2}}

\title{The permanent in the squarefree Nullsack\\ and Knapsack polynomials}
\author{Mihai Prunescu\thanks{Research Center for Logic, Optimization and Security (LOS),
Faculty of Mathematics and Computer Science, University of Bucharest, Academiei 14,
RO-010014 Bucharest, Romania. \texttt{mihai.prunescu@gmail.com}.}
\thanks{Simion Stoilow Institute of Mathematics of the Romanian Academy, Research Unit 5,
P.O. Box 1-764, RO-014700 Bucharest, Romania. \texttt{mihai.prunescu@imar.ro}.}}
\date{9 December 2026}
\begin{document}
\maketitle
\begin{abstract}
Let $N_n$ be the product of the $2^n-1$ nonempty subset sums of $n$ variables.
From a size-$s$ division-free circuit for $N_n$ we construct a circuit of size
$O((k+1)^3(s+n+1))$ over $\C(\varepsilon)$ whose homogeneous output specializes coefficientwise to the
ordinary permanent of order $k=\lfloor\sqrt{n-1}\rfloor$ at $\varepsilon=0$.
An integer encoding selects perfect matchings among the poles of a logarithmic
derivative. A truncated logarithm recovers the product of the entries in each matching.
The degree-component border bound for the permanent gives an exact circuit lower bound
of $\exp(\Omega((\log n)^2/(\log\log n)^2))$ for $N_n$ and the Knapsack polynomial
over every characteristic-zero integral domain. A second permanent theorem gives
$\exp(\Omega((\log n)^{4/3}))$ independently. For a polynomial with the same complex
zero set, the construction retains the multiplicity of each selected factor. This
identifies the obstruction to applying the reduction to an arbitrary equality test.
\end{abstract}

\section{Introduction}

For $\varnothing\ne S\subseteq[n]=\{1,\ldots,n\}$, let $h_S(x)=\sum_{i\in S}x_i$.
The two polynomials considered here are
\begin{equation}\label{eq:objects}
 N_n(x)=\prod_{\varnothing\ne S\subseteq[n]}h_S(x),
 \qquad
 K_n(x,a)=\prod_{\varnothing\ne S\subseteq[n]}(a-h_S(x)).
\end{equation}
In algebraic combinatorics $N_n$ is the \emph{total Boolean product polynomial}
of Billey, Rhoades and Tewari~\cite[(1.4)--(1.5)]{brt}. Its real zero set
is the resonance arrangement, also called the all-subsets arrangement~\cite{kuehne}.
The supports distinguish the linear factors, and each occurs once. Both products have
total degree $2^n-1$. Degree alone gives only a linear gate lower bound, since $r$
multiplications can raise the degree to $2^r$.

Over an integral domain, $N_n(x)=0$ asks whether a nonempty subset of the input
sums to zero, and $K_n(x,a)=0$ asks whether one sums to $a$. We allow $a=0$
and exclude the empty subset in both definitions. Nullsack was studied in the
language of abelian groups in~\cite{prunescu}, where the available arithmetic
consists of addition and subtraction. Once multiplication is available, a single
computed polynomial can vanish on all the required hyperplanes. Rybalov
explicitly raised the question of the cost of computing this product~\cite[slide~22]{rybalov}.
Fournier and Koiran~\cite{fk} discussed Knapsack in the setting of complex
algebraic decision trees. These questions belong to the unit-cost setting
of Blum, Shub and Smale~\cite{bss}.

Our reduction uses the permanent, a central polynomial in Valiant's algebraic
complexity theory~\cite{valiant}. An exact circuit for $N_n$ supplies an
\emph{approximation} to the permanent. We apply the degree-component border
bound of~\cite[Thm.~1.1]{openai} and, independently, the Laurent-series
approximation bound of~\cite[Thm.~1.4]{claude}. We give the
reduction explicitly, including its scalar inputs and its gate count. The
last section compares computing either polynomial with deciding its zero set.

\paragraph{Circuit conventions.}
For a commutative integral domain $D$ with identity, $L_D(f)$ is the least number
of binary $+,-,\times$ gates computing the formal polynomial $f$. Input variables
and scalars of $D$ are free, and a wire can be reused. Circuits are nonuniform in
$n$ and have unrestricted intermediate degrees. Over $\C$, write
$\bL^{[d]}_{\C}(f)$ for the least size $m$ such that a degree-$d$ form $f$ lies in the
Zariski closure of the degree-$d$ components of outputs of size-at-most-$m$
circuits, in the coefficient space of forms in the same variables.

\begin{theorem}[Permanent reduction]\label{th:main}
Let $n\ge2$ and $k=\lfloor\sqrt{n-1}\rfloor$. With an absolute constant $C$,
\[
  \bL^{[k]}_{\C}(\Per_k)\le C(k+1)^3\bigl(L_{\C}(N_n)+n+1\bigr).
\]
More precisely, there is a division-free circuit of this size over
$\C(\varepsilon)$ with homogeneous output of degree $k$. Every output coefficient
is regular at zero, and its value there is the corresponding coefficient of
$\Per_k$.
\end{theorem}

\begin{corollary}[Exact computation]\label{cor:main}
There are absolute constants $c>0$ and $n_0$ such that, for every
characteristic-zero integral domain $D$ and all $n\ge n_0$,
\begin{equation}\label{eq:strong}
 \min\{L_D(N_n),L_D(K_n)\}\ \ge \exp\!\left(c\,\frac{(\log n)^2}{(\log\log n)^2}\right).
\end{equation}
This rate uses the permanent clause of~\cite[Thm.~1.1]{openai}. Using
\cite[Thm.~1.4]{claude} separately gives the lower bound
$\exp(c'(\log n)^{4/3})$ for some absolute $c'>0$ and all sufficiently
large $n$. Both conclusions hold with scalar inputs restricted to $0,1$.
\end{corollary}

\section{Selecting the matching factors}\label{sec:selection}

Write $u=x_n$ and $E=[n-1]$. It is convenient to keep track of the multiplicities
from the start. Fix positive integers $p_T$, one for every nonempty $T\subseteq[n]$,
and a scalar $\gamma\in\C^\times$. Set
\[
 F(x)=\gamma\prod_{\varnothing\ne T\subseteq[n]}h_T(x)^{p_T},
 \qquad m_S=p_{S\cup\{n\}}\quad(S\subseteq E).
\]
Differentiating in $u$ before making any substitution gives the rational identity
\begin{equation}\label{eq:ld}
 \frac{\dd F}{F}=\sum_{S\subseteq E}\frac{m_S}{u+\sum_{e\in S} x_e}.
\end{equation}
The distinction between the two kinds of factors will be used throughout.
A nonempty $T\subseteq E$ gives $h_T=\sum_{e\in T}x_e$, which has
$u$-derivative zero. Each $S\subseteq E$, including $S=\varnothing$,
gives the factor $h_{S\cup\{n\}}=u+\sum_{e\in S}x_e$. Its $u$-derivative
is one, so it contributes its multiplicity $m_S$ in~\eqref{eq:ld}.
In particular the singleton $\{n\}$ contributes $m_{\varnothing}/u$.
For $F=N_n$ all residues are one.

Choose $k^2$ distinct elements of $E$ and identify them with the edges
$(i,j)$, $0\le i,j< k$, of the complete bipartite graph $K_{k,k}$. We regard a
matching as a subset of $E$. Define positive integer scores by
\begin{equation}\label{eq:markers}
 B=k+1,\qquad A=\sum_{d=0}^{2k-1}B^d,\qquad
 a_{ij}=B^i+B^{k+j},\qquad a_e=A+1\quad(e\text{ unmarked}).
\end{equation}

\begin{lemma}\label{lem:select}
For $S\subseteq E$, the equality $\sum_{e\in S}a_e=A$ holds precisely
for the perfect matchings.
\end{lemma}
\begin{proof}
An unmarked element alone exceeds $A$. For a subset of edges, the coefficients
of $B^0,\ldots,B^{2k-1}$ in its score sum are the row degrees followed by
the column degrees. All lie between $0$ and $k=B-1$, so these coefficients are
the actual base-$B$ digits. The digits of $A$ are all one. This requires and
suffices for each row and each column to be used once.
\end{proof}

Give each marked edge an independent variable $Z_e$. The polynomial recorded
by the selected residues will be
\begin{equation}\label{eq:weighted}
 W_p(Z)=\sum_{M\text{ perfect}} m_M\prod_{e\in M}Z_e .
\end{equation}
For $F=N_n$ this is the ordinary permanent
$\Per_k(Z)=\sum_{\pi\in\mathfrak S_k}\prod_{i=0}^{k-1}Z_{i,\pi(i)}$.
In particular, diagonal entries participate on the same footing as other entries.

\section{Recovering products from the residues}\label{sec:recover}

Let $K=\C(\varepsilon)$ and let $\cO=\C[\varepsilon]_{(\varepsilon)}$ be the ring
of rational functions regular at $\varepsilon=0$. Work in
$\mathcal A=K[Z][t]/(t^{k+1})$. For marked $e$, put
\[
 \ell_e=\sum_{d=1}^k\frac{(-1)^{d-1}}{d}\,t^dZ_e^d,
 \qquad \ell_e=0\ \text{for unmarked }e,\qquad \ell_S=\sum_{e\in S}\ell_e .
\]
The first expression is $\log(1+tZ_e)$ through order $k$.
For $\lambda=0,\ldots,k$, substitute
\begin{equation}\label{eq:sub}
 u=-A+\varepsilon,\qquad x_e=a_e-\varepsilon\lambda\ell_e ,
\end{equation}
and write $H_\lambda$ for the resulting $\varepsilon(\dd F)/F$.
At $t=0$, a factor $\sum_{e\in T}x_e$ omitting $u$ becomes the positive
integer $\sum_{e\in T}a_e$. A factor $u+\sum_{e\in S}x_e$ containing $u$
becomes $d_S+\varepsilon$, where $d_S=\sum_{e\in S}a_e-A$.
Both kinds have nonzero constant coefficient in $K$, so $F$ specializes
to a unit in $\mathcal A$.

\begin{lemma}\label{lem:poles}
The coefficients of $H_\lambda$ in $t,Z$ belong to $\cO$, and
\[
 H_\lambda\big|_{\varepsilon=0}
     =\sum_{M\text{ perfect}}\frac{m_M}{1-\lambda\ell_M}
      \pmod{t^{k+1}}.
\]
\end{lemma}
\begin{proof}
In~\eqref{eq:ld}, the summand with $d_S=0$ gives
$m_S/(1-\lambda\ell_S)$ after cancellation of $\varepsilon$.
Lemma~\ref{lem:select} describes exactly these $S$. For $d_S\ne0$ the summand is
\[
 m_S\frac{\varepsilon}{d_S+\varepsilon}
     \sum_{r=0}^{k}\left(\frac{\varepsilon\lambda\ell_S}{d_S+\varepsilon}\right)^r .
\]
The finite sum is exact in $\mathcal A$ since $t\mid\ell_S$.
Every coefficient belongs to $\varepsilon\cO$. There are finitely many
summands for each $n$, which proves the assertion.
\end{proof}

\begin{lemma}\label{lem:exp}
There are $w_0,\ldots,w_k\in\Q$, depending only on $k$, such that the
polynomial
\begin{equation}\label{eq:output}
 P_\varepsilon(Z)=[t^k]\sum_{\lambda=0}^{k}w_\lambda H_\lambda
\end{equation}
belongs to $\cO[Z]$ and $P_0=W_p$.
\end{lemma}
\begin{proof}
Choose the weights by the moment equations
\[
 \sum_{\lambda=0}^k w_\lambda\lambda^r=\frac1{r!}
       \qquad(0\le r\le k),
\]
where $\lambda^0=1$ also for $\lambda=0$. Their matrix is the transpose
of the evaluation matrix for polynomials of degree at most $k$ at
$0,\ldots,k$. The evaluation map is an isomorphism over $\Q$, by the root
bound, so the weights exist. For a selected matching the geometric series for
$(1-\lambda\ell_M)^{-1}$ and these equations give
\begin{equation}\label{eq:exp}
 \sum_{\lambda=0}^k\frac{w_\lambda}{1-\lambda\ell_M}
    =\sum_{r=0}^k\frac{\ell_M^r}{r!}
    =\prod_{e\in M}(1+tZ_e)\pmod {t^{k+1}}.
\end{equation}
For the second equality, apply the formal identities $\exp(v+w)=\exp(v)\exp(w)$
and $\exp(\log(1+y))=1+y$ to series of zero constant term before truncating.
The first follows from the binomial theorem. For the second,
$\exp(\log(1+y))/(1+y)$ has derivative zero and constant term one in
$\Q[[y]]$. A perfect matching has exactly $k$ edges, so its contribution at
$t^k$ is $\prod_{e\in M} Z_e$. Multiplying by $m_M$ and summing as in
Lemma~\ref{lem:poles} gives~\eqref{eq:weighted}.
\end{proof}

Section~\ref{sec:five} works out these weights and the resulting output for
a two-by-two matrix, starting from an arithmetic circuit for $N_5$.

\section{Constructing the circuit}\label{sec:circuit}

\begin{proposition}\label{prop:weighted}
From any size-$s$ circuit for $F$, a division-free circuit over
$K=\C(\varepsilon)$ computes $P_\varepsilon$ of~\eqref{eq:output} with at most
$C(k+1)^3(s+n+1)$ gates. Its output is homogeneous of degree $k$, and the
constant $C$ is independent of the multiplicities.
\end{proposition}

\begin{proof}
Propagate a value and its $u$-derivative through the original circuit. The
derivatives of $u$ and the other inputs are respectively one and zero. For
a sum or difference take the same operation on the derivatives. For a product
$ab$ use $a'b+ab'$. This computes $F$ and $\dd F$ together at cost $O(s+1)$,
with common wires retained. Only this one-variable instance of circuit
differentiation is needed (compare~\cite{bs}).

Fix $\lambda$ and apply the substitution~\eqref{eq:sub} to this differentiated
circuit. Store the coefficients of $t^0,\ldots,t^k$ at each wire. Successive
powers of $Z_e$ and scalar multiplications prepare all inputs in
$O((k+1)n)$ gates. Additions are componentwise. Multiplication uses truncated
convolution, which costs $O((k+1)^2)$ gates per original gate.

Write the coefficients of the computed $F$ as $D_0,\ldots,D_k$. The check
after~\eqref{eq:sub} shows $D_0\in K^\times$, independent of $Z$.
Use $D_0^{-1}$ as a scalar input and compute the coefficients of $1/F$ by
\[
 V_0=D_0^{-1},\qquad
 V_d=-D_0^{-1}\sum_{j=1}^d D_jV_{d-j}\quad(1\le d\le k).
\]
These formulas successively set the coefficients of $F V$ to those of one.
They cost $O((k+1)^2)$ gates, including the final truncated product with
$\dd F$ up to an absolute factor. Multiply by $\varepsilon$, combine the
$k+1$ samples as in~\eqref{eq:output}, and take the wire of order $k$.
This gives the stated gate count. The expansion over all subsets in
\eqref{eq:ld} served to identify the result. The circuit itself uses the
given gates for $F$.

At each input the coefficient of order $d$ is homogeneous of degree $d$
in $Z$, with zero allowed. Addition, convolution and the displayed inverse
recursion preserve this property, so the selected output is homogeneous of
degree $k$. Lemma~\ref{lem:exp} identifies its specialization at zero.
\end{proof}

\begin{proof}[Proof of Theorem~\ref{th:main}]
Apply Proposition~\ref{prop:weighted} with $F=N_n$, so $W_p=\Per_k$.
Choose nonzero complex numbers tending to zero and avoiding the finitely many
poles of the scalar inputs. Each specialized circuit has the stated gate
count. Its output is a degree-$k$ form whose coefficient vector tends to
that of $\Per_k$. Every polynomial equation satisfied by all the
size-bounded degree-$k$ components persists at the limit, giving the
claimed Zariski-closure inclusion.
\end{proof}

The use of free target scalars is material. For $F=N_n$, the factors
$u+\sum_{e\in M}x_e$, one for each of the $k!$ perfect matchings $M$,
have constant coefficient $\varepsilon$ in $t$. All other factors
have nonzero value at $t=\varepsilon=0$. Thus $D_0^{-1}$ has a pole of order
$k!$, although the final output coefficients are regular. Each admissible
specialization supplies a single complex scalar there. The gate estimate
measures arithmetic operations and makes no precision or bit-cost assumption.

\subsection{A three-gate example with every wire shown}\label{sec:three}

Take $n=2$. Write $x=x_1$, $u=x_2$ and $z=Z_{00}$. A circuit for
$F=N_2=xu(x+u)$ has the following three gates.
\[
 p=u+x,\qquad q=xu,\qquad F=pq.
\]
Write $\dot g=\partial_u g$. The differentiated circuit carries two wires
for each $g$. Its input pairs are $(x,0)$ and $(u,1)$. The two wires for
the last gate are $pq$ and $\dot p\,q+p\,\dot q=q+px$. Thus, after simplifying
products by zero and one, the original three gates need just one further
multiplication and one addition to produce both outputs. In general it is
the \emph{wires} that come in pairs. A product derivative may need two
multiplications and an addition.

Here $k=1$, $a_1=A=3$, and we discard $t^2$. For a single sample
$\lambda\in\{0,1\}$ put $h=\varepsilon-3$ and $v=-\varepsilon\lambda z$.
The substitution is $u=h$, $x=3+vt$. The table evaluates the differentiated
circuit. The pair $(a,b)$ in either of its last two columns denotes the
coefficients of $a+bt$. In particular $\dot u=1$ because differentiation
was done before assigning $u=h$.
\[
\renewcommand{\arraystretch}{1.2}
\begin{array}{c|c|c|c}
 g & \dot g \text{ in the source variables}
   & ([t^0]g,[t]g) & ([t^0]\dot g,[t]\dot g) \\ \hline
 x     & 0      & (3,v) & (0,0)\\
 u     & 1      & (h,0) & (1,0)\\
 p=u+x & 1      & (\varepsilon,v) & (1,0)\\
 q=xu  & x      & (3h,hv) & (3,v)\\
 F=pq  & q+px   & (3h\varepsilon,h(3+\varepsilon)v)
                          & (3(h+\varepsilon),2\varepsilon v)
\end{array}
\]
Read the last row as $F=D_0+D_1t$ and $\dot F=J_0+J_1t$ modulo $t^2$.
To compute $1/F$, the circuit takes $b=(3h\varepsilon)^{-1}$ as a scalar
input. The equations $D_0V_0=1$, $D_0V_1+D_1V_0=0$ give the two wires
\[
 V_0=b,\qquad V_1=-bD_1V_0=-\frac{(3+\varepsilon)v}{9h\varepsilon^2}.
\]
Multiplication by the numerator and extraction of the last coefficient give
\[
 [t]H_\lambda=\varepsilon(J_0V_1+J_1V_0)
       =-v/\varepsilon=\lambda z .
\]
For instance, at $\lambda=\varepsilon=1$ the three pairs are
$D=(-6,8z)$, $J=(-3,-2z)$ and $V=(-1/6,-2z/9)$, and the two terms in
the final addition are $2z/3$ and $z/3$. The moment equations give
$(w_0,w_1)=(0,1)$, so the resulting wire outputs $P_\varepsilon=z$.
For this source the output already equals $\Per_1$ at every admissible
nonzero parameter value.

\subsection{The complete circuit for a two-by-two permanent}\label{sec:five}

Now take $n=5$, $k=2$ and $u=x_5$. In row order $00,01,10,11$, the four
edge inputs are $x_1,\ldots,x_4$, their scores are $(10,28,12,30)$, and their
matrix variables are $(z_1,z_2,z_3,z_4)=(Z_{00},Z_{01},Z_{10},Z_{11})$.
The target score is $40$. We give the circuit for all 31 factors of $N_5$.

\paragraph{The source gates and their derivatives.}
Index the nonempty subsets of $\{1,\ldots,5\}$ by integers $1\le m\le31$,
using bit $2^{j-1}$ for $x_j$. Let $l(m)$ be the smallest power of two
appearing in $m$'s binary expansion. Let $L_m$ be the sum of the variables
in subset $m$, and let $G_m$ be the product of $L_1,\ldots,L_m$.
The entire source circuit is specified by the assignments
\[
\begin{aligned}
 L_{2^{j-1}}&=x_j &&(1\le j\le5),\\
 L_m&=L_{m-l(m)}+L_{l(m)} &&(m\text{ not a power of two}),\\
 G_1&=L_1,\qquad G_m=G_{m-1}L_m &&(2\le m\le31).
\end{aligned}
\]
There are 26 additions and 30 products, with output $G_{31}=N_5$. For
$m\le15$ the factor $L_m$ omits $u$ and $\dot L_m=0$. For $m\ge16$ it
contains $u$ and $\dot L_m=1$. The product-rule wires therefore simplify to
\[
 \dot G_1=\cdots=\dot G_{15}=0,\qquad \dot G_{16}=G_{15},\qquad
 \dot G_m=\dot G_{m-1} L_m+G_{m-1}\quad(17\le m\le31).
\]
This adds 15 products and 15 additions. The resulting 86-gate circuit has
outputs $G_{31}$ and $\dot G_{31}$, with each earlier $G_m$ computed once.

\paragraph{The arithmetic inside the named gates.}
A triple $a=(a_0,a_1,a_2)$ represents $a_0+a_1t+a_2t^2$ modulo $t^3$.
For triples $a,c$ define
\begin{align*}
 \mathsf{Add}(a,c)&=(a_0+c_0,\ a_1+c_1,\ a_2+c_2),\\
 \mathsf{Mul}(a,c)&=(a_0c_0,\ a_0c_1+a_1c_0,\
                           a_0c_2+a_1c_1+a_2c_0).
\end{align*}
One $\mathsf{Add}$ expands into three ordinary additions. One $\mathsf{Mul}$
expands into six multiplications and three additions. For a denominator
triple $D$ and a supplied scalar $b=D_0^{-1}$, the gate
$\mathsf{Inv}_b(D)=(V_0,V_1,V_2)$ abbreviates three successive assignments,
\begin{equation}\label{eq:inv-example}
 V_0=b,\qquad V_1=-bD_1V_0,\qquad
 V_2=-b(D_1V_1+D_2V_0)=b^3D_1^2-b^2D_2 .
\end{equation}
The last assignment cancels the $t^2$ coefficient of $D V$. Once $b$ is
supplied, the three named gates expand entirely into binary arithmetic.

\paragraph{The transformed circuit.}
Run the following list for each $\lambda=0,1,2$. Prepare the five input triples
\[
 X_j=(a_j,-\varepsilon\lambda z_j,\,\varepsilon\lambda z_j^2/2)
       \quad(1\le j\le4),\qquad X_5=(\varepsilon-40,0,0),
\]
where $a_j$ is the $j$th score above. These triples use a square and scalar
multiplications for each $z_j$. The arrays $T_m,E_m,C_m$ carry the three
coefficients of $L_m,G_m,\dot G_m$, respectively. Wiring is by increasing
$m$ within each row of the following circuit description.
\begin{equation}\label{eq:full-example}
\begin{aligned}
 T_{2^{j-1}}&=X_j                            &&(1\le j\le5),\\
 T_m&=\mathsf{Add}(T_{m-l(m)},T_{l(m)})  &&(m\text{ not a power of two}),\\
 E_1&=T_1,\quad E_m=\mathsf{Mul}(E_{m-1},T_m) &&(2\le m\le31),\\
 C_1&=\cdots=C_{15}=(0,0,0),\quad C_{16}=E_{15},\\
 C_m&=\mathsf{Add}\bigl(\mathsf{Mul}(C_{m-1},T_m),E_{m-1}\bigr)
                                                &&(17\le m\le31).
\end{aligned}
\end{equation}
For instance, $T_{25}=\mathsf{Add}(\mathsf{Add}(X_5,X_4),X_1)$
represents the factor $u+x_1+x_4$. Its three wires are
$(\varepsilon,-\varepsilon\lambda(z_1+z_4),
\varepsilon\lambda(z_1^2+z_4^2)/2)$.
The factor $T_{22}$ with $u+x_2+x_3$ has the same constant coefficient
$\varepsilon$. These are exactly the two perfect matchings.

Set $D=E_{31}$ and $J=C_{31}$. To identify the scalar input for
$\mathsf{Inv}$, put $a(S)=\sum_{j\in S}a_j$ for $S\subseteq[4]$. All
three runs use the same scalar $b$, determined by
\[
 b^{-1}=D_0=\prod_{\varnothing\ne S\subseteq[4]}a(S)\,
                \prod_{S\subseteq[4]}\bigl(\varepsilon+a(S)-40\bigr).
\]
With $V=\mathsf{Inv}_b(D)$ from~\eqref{eq:inv-example}, the last wire for this
run and the output combining the three runs are
\begin{equation}\label{eq:last-example}
 Y_\lambda=\varepsilon(J_0 V_2+J_1 V_1+J_2 V_0),\qquad
 P_\varepsilon=-\tfrac14 Y_0+\tfrac32 Y_1-\tfrac14 Y_2 .
\end{equation}
Here $Y_\lambda=[t^2]H_\lambda$. Thus~\eqref{eq:full-example}
and~\eqref{eq:last-example}, with the three gate expansions, specify the
division-free circuit through its final polynomial output.

\paragraph{Reading the output.}
The following calculation checks what the circuit computes, including at a
finite parameter value. Write $s_S=\sum_{j\in S}z_j$,
$q_S=\sum_{j\in S}z_j^2$, and
$r_S=\varepsilon/(\varepsilon+a(S)-40)$. In~\eqref{eq:ld} the contribution
to $H_\lambda$ from $u+\sum_{j\in S}x_j$ is
$r_S/(1-r_S\lambda(ts_S-t^2q_S/2))$ modulo $t^3$. Its $t^2$ coefficient is
$\lambda^2 r_S^3s_S^2-\lambda r_S^2q_S/2$. Weighting by~\eqref{eq:last-example}
gives the exact identity
\[
 P_\varepsilon=\tfrac12\sum_{S\subseteq[4]}
               \left(r_S^3s_S^2-r_S^2q_S\right).
\]
For instance, $S=\{1\}$ alone contributes
$15\varepsilon^2 z_1^2/(\varepsilon-30)^3$, which vanishes in the limit.
For the matchings $S=\{1,4\},\{2,3\}$ one has $r_S=1$, while for every
other $S$ one has $r_S\to0$. Put $T=\sum_{j=1}^4z_j^2$ and
$W=z_1z_4+z_2z_3$. The three run outputs at the limit are
\[
\renewcommand{\arraystretch}{1.15}
\begin{array}{c|ccc}
 \lambda & 0 & 1 & 2 \\ \hline
 Y_\lambda\big|_{\varepsilon=0}&0&T/2+2W&3T+8W\\
 w_\lambda&-1/4&3/2&-1/4
\end{array}
\]
Consequently $P_0=\tfrac32(T/2+2W)-\tfrac14(3T+8W)=W=\Per_2(Z)$.
On the matrix $\left(\begin{smallmatrix}1&2\\3&4\end{smallmatrix}\right)$,
the three entries in the first output row are $0,35,170$ and their weighted
sum is $10=1\cdot4+2\cdot3$. At $\varepsilon=1/10$ on the same matrix,
the wires $Y_0,Y_1,Y_2$ instead give approximately
$0,34.96532815,169.93873754$, so the finite-parameter output is
$P_{1/10}\approx9.96330784$.

\section{The lower bounds and the target variable}\label{sec:bounds}

\begin{proof}[Proof of Corollary~\ref{cor:main}]
Let $s=L_{\C}(N_n)$ and $\rate(q)=(\log q)^2/(\log\log q)^2$ for large $q$,
with natural logarithms. Over $\C$, the permanent clause of
\cite[Thm.~1.1]{openai} gives $\bL^{[q]}_\C(\Per_q)\ge\exp(b\rate(q))$
for an absolute $b>0$ and every sufficiently large $q$. Its circuit model
allows binary $+,-,\times$, arbitrary scalars and unrestricted intermediate
degrees. Its target is the degree-$q$ component in $q^2$ independent variables.
Theorem~\ref{th:main} therefore yields
\[
 \exp(b\rate(k))\le C(k+1)^3(s+n+1).
\]
Here $\log k/\log n\to1/2$, so $\rate(k)/\rate(n)\to1/4$.
Since $\rate(n)/\log n\to\infty$, the polynomial factor and the additive
term $n+1$ can be absorbed by decreasing the positive constant in the
exponent. This proves~\eqref{eq:strong} for $N_n$ over $\C$.

For the other rate use~\cite[Def.~1.3 and Thm.~1.4]{claude}. The embedding
$\C(\varepsilon)\hookrightarrow\C((\varepsilon))$ sends regular functions to
power series. The output of Theorem~\ref{th:main} is therefore of the form
$\Per_k+\varepsilon G$, $G\in\C[[\varepsilon]][Z]$, precisely the required
Laurent-series approximation. In the gate convention of~\cite{claude} input
nodes are charged and arithmetic nodes add or multiply. A circuit with $m\ge1$
binary operations has at most $2m$ used input nodes after pruning. Each
subtraction costs at most one extra multiplication by a shared $-1$, giving
at most $4m+1$ nodes. That theorem gives $k^{b'(\log_2 k)^{1/3}}$ as a lower
bound in this convention. Since $\log k\sim(\log n)/2$, the polynomial
overhead again leaves $s\ge\exp(c'(\log n)^{4/3})$ after decreasing $c'$.

For a characteristic-zero domain $D$, take the subfield of
$\operatorname{Frac}(D)$ generated over $\Q$ by the finitely many scalars
in a proposed circuit. It embeds into $\C$. Indeed, a finite transcendence
basis can be sent to algebraically independent complex numbers, since at each
step the elements algebraic over the previously generated countable subfield
form a countable subset of $\C$. The remaining finite algebraic extension embeds
by successively choosing roots of transported minimal polynomials in $\C$.
The embedding fixes the integer coefficients of $N_n$. It transports the
circuit without changing its size, so the same constants and thresholds
work for every $D$.

Finally, for every $n\ge1$ the number $2^n-1$ of nonempty subsets is odd,
hence
\begin{equation}\label{eq:kzero}
 K_n(x,0)=-N_n(x),\qquad L_D(K_n)\ge L_D(N_n)-1.
\end{equation}
Substitute the scalar $0$ for $a$ and subtract the result from $0$. The cost
is at most one additional gate even with only $0,1$ available. Decreasing
the exponent constant once more absorbs this gate. Restricting the scalar
inputs in the source circuit preserves both lower bounds.
\end{proof}

The strongest rate in~\eqref{eq:strong} uses the written border theorem of the
November 24 preprint. Its published Lean scope covers an eventual
superpolynomial bound for \emph{exact} permanent circuits and lists the
quantitative border estimate as unformalized~\cite{openai}. The formalization
accompanying~\cite{claude} includes its Laurent-series approximation theorem.

The same bounds apply to pointwise computation on $D^n$ for $N_n$ and on
$D^{n+1}$ for $K_n$. A characteristic-zero domain is infinite, and a polynomial
over its fraction field that vanishes on a Cartesian power of $D$ is zero,
by the univariate root bound and induction on the number of variables.
Appending the target as another input also gives the identity
\[
 N_{n+1}(-x_1,\ldots,-x_n,a)=-a\,N_n(x)K_n(x,a).
\]
Subsets omitting the new coordinate give $-N_n$, the new singleton gives $a$,
and all other subsets give the factors of $K_n$.

\section{What can be deduced for equality tests?}\label{sec:decision}

For $G\in\C[x_1,\ldots,x_n]$ write $V(G)$ for its complex zero set.
A single test $G=0$ recognizes Nullsack exactly when $V(G)=V(N_n)$.

\begin{proposition}\label{prop:test}
The polynomials giving such a test are precisely
$G=\gamma\prod_{\varnothing\ne T\subseteq[n]} h_T^{p_T}$ with
$\gamma\in\C^\times$ and integers $p_T\ge1$. A circuit for $G$ gives the
approximation to $W_p$ in Proposition~\ref{prop:weighted}. In particular
the lower bounds of Corollary~\ref{cor:main} for $N_n$ also hold for
$\gamma N_n^r$, uniformly in $\gamma\ne0$ and the integer $r\ge1$.
\end{proposition}
\begin{proof}
If $V(G)=V(N_n)$, the nonzero polynomial $G$ vanishes identically on each
hyperplane $h_T=0$. Taking $h_T$ as a linear coordinate shows that $h_T$
divides $G$. Conversely, for any irreducible factor $q$ of $G$,
$V(q)\subseteq V(N_n)$. By the Nullstellensatz,
$N_n\in\sqrt{(q)}=(q)$ since $q$ is prime. Unique factorization makes $q$
proportional to one of the $h_T$. This proves the claimed form, whose
zero set is visibly correct. Proposition~\ref{prop:weighted} applies to this
very circuit. For a common multiplicity $r$ its output specializes to
$r\Per_k$. Scaling by $1/r$ costs at most one target gate. The argument
of Section~\ref{sec:bounds} gives both lower bounds independently of $r$.
\end{proof}

More generally, if $m_M=\alpha\prod_{e\in M}b_e$ for all selected matchings,
where $\alpha$ and the $b_e$ are nonzero complex scalars, substitute
$Z_e/b_e$ for $Z_e$ and scale by $1/\alpha$. This also recovers the ordinary
permanent at a cost of $O(k^2)$ further gates. For an arbitrary exact test,
the factorization alone guarantees only that the $m_M$ are positive integers.
Neither permanent theorem cited above supplies a bound for every such $W_p$.

Suppose a finite deterministic circuit or computation tree over $\C$ decides
Nullsack using division-free arithmetic, equality tests and Boolean outputs. Follow its
generic path, taking equality exactly when the test difference along the
path is the zero polynomial. Let $Q$ be the product of the nonzero test
differences on this path (empty product one). Every input where $Q\ne0$
follows the same path. Since $QN_n$ is a nonzero polynomial, some such
input lies outside Nullsack and the leaf must reject. Correctness now forces
$V(N_n)\subseteq V(Q)$, hence $N_n\mid Q$ by divisibility on each hyperplane.
The path thus supplies a nonzero multiple of $N_n$, possibly with additional
irreducible factors. Forming the differences and their product costs at most
two extra arithmetic gates per test. The same path argument also applies to a tree with
arithmetic outputs at its leaves. If the tree computes the \emph{value} of
$N_n$, its generic path computes a polynomial agreeing with $N_n$ on a
Zariski-dense open set, hence on all of $\C^n$.

There is a classical quadratic decision bound available by a different argument.
Put $b=\lfloor n/2\rfloor$ and $r=n-b$. Fix $x_j=2^{j-1}$ for $1\le j\le b$.
For each remaining variable $y_i$, the equations $y_i=-j$,
$0\le j<2^b$, occur among the restricted Nullsack hyperplanes. This follows
by using the binary expansion of $j$, including $j=0$ for the singleton.
These cuts give $(2^b+1)^r$ open boxes. None of the other subset equations
holds on an entire box, since it is either a nonconstant affine equation
or a nonzero sum of fixed positive numbers. Each box therefore contains
a point of the complement. Distinct boxes lie on opposite sides of one
of the displayed hyperplanes, so these points belong to distinct components
of the restricted real complement. Ben-Or's component bound~\cite[Thm.~4]{benor}
gives computation-tree height $\Omega(r\log(2^b+1))-O(r)=\Omega(n^2)$.
A complex computation on this real slice can be simulated by real and imaginary
parts at constant cost per arithmetic operation or equality test. Hence the
quadratic bound applies to worst-case sequential tree height over $\C$ and
to total decision-circuit size, since a circuit can be evaluated in topological
order.

Finally, $x\mapsto(x,0)$ reduces Nullsack membership to Knapsack membership by
\eqref{eq:kzero}. A Knapsack decider therefore supplies a Nullsack decider at
the same arithmetic and test cost. A superpolynomial lower bound for arbitrary
equality decisions, even for one polynomial with unrestricted positive
multiplicities, remains open in this argument.

\paragraph{AI assistance.}
This paper was produced in an AI-assisted workflow. AI assistants explored candidate constructions, found proofs, and computed numerical experiments.

\end{document}